\documentclass[a4paper,10pt,twoside]{amsart}
\usepackage[english]{babel}
\usepackage[utf8]{inputenc}
\usepackage[a4paper,inner=2.2cm,outer=2.2cm,top=4cm,bottom=4cm,pdftex]{geometry}
\usepackage{fancyhdr}
\usepackage{color}
\usepackage{bold-extra}
\usepackage{mathrsfs}

\usepackage{comment}
\usepackage{graphics}
\usepackage{aliascnt}
\usepackage[pdftex,citecolor=green,linkcolor=red]{hyperref}
\usepackage{mathtools}
\usepackage{mathdots}

\usepackage{amsmath}
\usepackage{amsfonts}
\usepackage{amssymb}
\usepackage{amsthm}
\usepackage{enumerate}
  
\newtheorem{theorem}{Theorem}[section]
\newtheorem{corollary}[theorem]{Corollary}

\newtheorem{lemma}[theorem]{Lemma}
\newtheorem{prop}[theorem]{Proposition}
\newtheorem{question}[theorem]{Question}
\theoremstyle{definition}

\newtheorem{rem}[theorem]{Remark}

\numberwithin{equation}{section}

\newcommand\R{\mathbb{R}}
\newcommand\Z{\mathbb{Z}}
\newcommand\N{\mathbb{N}}
\newcommand\C{\mathbb{C}}

\newcommand\eps{\varepsilon}

\usepackage{tikz}
\usetikzlibrary{calc}
\newlength{\lyxlabelwidth}      
	{\settowidth{\lyxlabelwidth}{#2}
		\begin{description}[font=\normalfont,style=sameline,
			leftmargin=\lyxlabelwidth,#1]}
	{\end{description}}

\begin{document}

\title{On the Cubic Moment of Hardy's Function}

\author{Jesse J\"a\"asaari}
\address{Department of Mathematics and Statistics\\
  P.O. Box 68, 00014\\
  University of Helsinki, Finland}
  \email{jesse.s.jaasaari@helsinki.fi}
  
\subjclass[2020]{Primary 11L07; Secondary 11L03}

\maketitle  
  
\begin{abstract}
We show that the cubic moment of Hardy's function $Z(t)$ satisfies the bound $\int_1^T Z(t)^3\,\mathrm d t\ll T^{1-1/800}$.  
\end{abstract}

\section{Introduction}

\noindent Hardy's function is defined by
\[
Z(t):=\zeta\left(\frac12+it\right)\chi\left(\frac12+it\right)^{-1/2},
\]
where $\zeta(s)$ is the Riemann zeta function satisfying the functional equation $\zeta(s)=\chi(s)\zeta(1-s)$. The function $Z(t)$ is real-valued, even, and smooth. For a comprehensive treatment, see Ivi\'c's book \cite{Ivic_book} as well as some of his other papers \cite{Ivic1,Ivic2017,Ivic2,Ivic3} on the subject. Hardy originally introduced $Z(t)$ to study the zeroes of $\zeta(s)$ on the critical line. Indeed, we have $|Z(t)|=|\zeta(1/2+it)|$ and so the zeroes of Hardy's function correspond to the zeroes of the Riemann zeta function on the critical line. 

One way to understand the behaviour of $Z(t)$ is by studying its moments. Given $k\in\N$ and $T\geq 1$, the $k^{\text{th}}$ moment of $Z(t)$ is given by
\[
\mathcal F_k(T):=\int\limits_1^T Z(t)^k\,\mathrm d t. 
\]
For even $k$, $\mathcal F_k(T)$ is the corresponding moment of $|\zeta(s)|$ on the critical line. Therefore it is natural to concentrate on the odd moments.

For $k=1$, Korolev \cite{Korolev} and Jutila \cite{Jutila09, Jutila11} independently proved the optimal bound $\mathcal F_1(T)\ll T^{1/4}$. Higher (odd) moments have proved to be more elusive, but an asymptotic formula for the related discrete third moment of the Riemann zeta function at generalised Gram points is known thanks to the work of Kalpokas, Korolev, and Steuding \cite{KKS2013} (see also earlier work \cite{Kalpokas-Steuding2011}). In particular, Ivi\'c posed the following question during the conference ``Elementary and Analytic Number Theory" at the Mathematisches Forschungsinstitut Oberwolfach in $2003$. 

\begin{question}\label{Question}
Does there exist a constant $c$ with $0<c<1$ such that $\mathcal F_3(T)\ll T^c$?
\end{question}
\noindent Our main result gives an affirmative answer to Ivi\'c's question.
\begin{theorem}\label{Main_theorem}
We have $\mathcal F_3(T)\ll T^{1-1/800}$.
\end{theorem}

\noindent This is a consequence of the following exponential sum estimate involving the ternary divisor function. As usual, we write $e(x):=e^{2\pi ix}$.

\begin{theorem}\label{exp_sum}
Let $x\geq 2$. Then we have
\[
\sum_{m\leq x}d_3(m)e\left(\frac32 m^{2/3}\right)\ll x^{5/6-1/1200}.
\]
\end{theorem}
\noindent Indeed, Ivi\'c proved \cite[(1.2)]{Ivic2017} an estimate
\[
\int\limits_T^{2T} Z(t)^3\,\mathrm d t=2\pi\sqrt{\frac 23}\sum_{\left(\frac T{2\pi}\right)^{3/2}\leq n\leq\left(\frac T{\pi}\right)^{3/2}}\frac{d_3(n)}{n^{1/6}}\cos\left(3\pi n^{2/3}+\frac\pi8\right)+O_\eps\left(T^{3/4+\eps}\right)
\]
from which we see that an estimate of the form
\[
\sum_{m\leq x}d_3(m)e\left(\frac32 m^{2/3}\right)\ll x^{\alpha}
\]
implies
\[
\mathcal F_3(T)\ll_\eps T^{3\alpha/2-1/4}+T^{3/4+\eps}.
\]
Previously Ivi\'c had noted \cite{Ivic2017} that the exponential sum above is bounded by $\ll_\eps x^{5/6+\eps}$ and any power saving over this bound would yield an affirmative answer to Question \ref{Question}. As discussed in \cite{Kaneko--Leung}, the difficulty in the estimation of this non-linear exponential sum lies in the presence of $d_3(m)$, which is quite difficult to handle. In fact, applying Voronoi summation is not particularly helpful here. Moreover, writing $m=abc$ transforms the original exponential sum into a three-dimensional exponential sum over the variables $a,b,c\in\N$, but the classical theory of exponent pairs is not capable of yielding any non-trivial bounds. However, we show in this paper that multidimensional versions of van der Corput's A- and B-processes (due to Graham--Kolesnik and Sargos, respectively) are flexible enough, along with careful stationary phase calculations, to obtain sufficient cancellation in the exponential sum involving $d_3(m)$ with the phase $3m^{2/3}/2$.

\begin{rem}\label{remark}
\begin{enumerate}
\item Ivi\'c has conjectured \cite[(1.5)]{Ivic2017} that a much stronger estimate
\begin{align}\label{conj}
\mathcal F_3(T)\ll_\eps T^{3/4+\eps}
\end{align}
holds. He also showed that such an estimate holds on average \cite[(2.5), (3.25)]{Ivic2017}.


\item The exponent $1-1/800$ in the main theorem can certainly be improved by the methods used in this paper. It seems that the ideas behind this work are robust enough to yield an estimate $\mathcal F_3(T)\ll T^{15/16}$. Indeed, after this preprint was written, the author prompted ChatGPT to ascertain whether the exponent $1-1/800$ in Theorem \ref{Main_theorem} can be improved just by optimising the argument without introducing any new ideas. This resulted a more involved variant of the method developed in this paper and yielded an exponent $1-1/16=15/16$ in Theorem \ref{Main_theorem}. This argument was then reviewed by the author, but it is not presented here as the main purpose of this paper is to obtain any exponent strictly less than one. It seems that additional ideas are most likely required to obtain the expected bound (\ref{conj}).  
\end{enumerate}
\end{rem}
\noindent Finally, we state the following consequence of Theorem \ref{Main_theorem}.
\begin{corollary}
Let us write
\[
Z_+(t):=\max\{Z(t),0\}\quad \text{and}\quad Z_-(t):=\min\{Z(t),0\}
\]
for $t\in\R$. Then we have
\[
\int\limits_1^T|Z_\pm(t)|^3\,\mathrm d t=\frac12\int\limits_1^T\left|\zeta\left(\frac12+it\right)\right|^3\,\mathrm d t+O\left(T^{1-1/800}\right).
\]
\end{corollary}
\noindent Indeed, this follows by noting that 
\[
|Z_\pm(t)|^3=\frac12\left(|Z(t)|^3\pm Z(t)^3\right)
\]
and $|Z(t)|=|\zeta(1/2+it)|$. For comparison, it is known that
\[
\int\limits_1^T\left|\zeta\left(\frac12+it\right)\right|^3\,\mathrm d t\asymp T(\log T)^{9/4},
\]
see \cite{Radziwill--Sound2013, Heap--Radziwill--Sound2019}. 

\section{The Strategy}

\noindent In this section we explain the main ideas behind the proof of Theorem \ref{exp_sum}. For simplicity we ignore some technical points, such as smooth weights, in this overview. Smoothly decomposing the ternary divisor function and applying truncated Perron's formula we are reduced to estimating the exponential sum\footnote{Throughout this paper the notation $\ell\sim L$ means that $L\leq\ell\leq 2L$.}
\begin{align}\label{exp-sum1}
\sum_{\substack{a\sim A\\
b\sim B\\
c\sim C}}e\left(\frac32(abc)^{2/3}-\frac{t}{2\pi}\log\left(\frac{abc}{ABC}\right)\right)
\end{align}
with $ABC\asymp x$ uniformly in $|t|\ll x^{1/5}$. Suppose that $C=\max\{A,B,C\}$, which in particular means that $x^{1/3}\ll C\ll x$. If $C\gg x^{1/3+1/300}$, we apply the Poisson summation formula to the $c$-sum and evaluate the resulting integrals by the stationary phase method. The Cauchy--Schwarz inequality and van der Corput's second derivative estimate then give the required bound.

The main novelty of this work is to treat the range $x^{1/3}\ll C\ll x^{1/3+1/300}$. We begin by applying the three-dimensional A-process, which leads us to estimate the sum
\begin{align*}
&\sum_{\substack{h_1,h_2,h_3\in\Z \\
|h_j|<H_j}}\bigg|\sum_{\substack{n_1\sim A \\
n_2\sim B \\
n_3\sim C}}e\left(f(n_1+h_1,n_2+h_2,n_3+h_3)-f(n_1,n_2,n_3)-\frac t{2\pi}\log\left(\frac{(n_1+h_1)(n_2+h_2)(n_3+h_3)}{n_1n_2n_3}\right)\right)\bigg|,
\end{align*}
which bounds the absolute square of (\ref{exp-sum1}) after multiplying by $x^{125/189}$. Here 
\[
f(y_1,y_2,y_3):=\frac32(y_1y_2y_3)^{2/3},
\]
for suitably chosen parameters $H_1,H_2,H_3$. Concerning the sizes of these parameters, firstly we need to choose them so that $H_1H_2H_3$ is large enough in order to handle the zero shift $h_1=h_2=h_3=0$.  Let us consider the sum inside the absolute values for fixed $h_1,h_2,h_3$. We write $X=(ABC)^{1/3}$ and estimate the sum differently depending on the size of $R:=\max\{X|h_1|/A,X|h_2|/B,X|h_3|/C\}$. We will choose the parameters $H_j$ so that $R\ll x^{69/350}$. Furthermore, we need to choose $H_1,H_2,H_3$ with specific sizes relative to each other to guarantee that the integral arising from an application of the multi-dimensional B-process can be handled well enough using the second derivative test in the sums with $R\gg x^{1/27}$.  

With such choices, the sum with $R=0$ is easy to dispose of. Consider then sums with $0<R\ll x^{1/27}$. If $R=X|h_j|/A_j$ (for some $j\in\{1,2,3\}$ where $(A_1,A_2,A_3)=(A,B,C)$), the idea is to estimate the $n_j$-sum using the second derivative test and then average over the other two variables trivially. The second derivative bound turns out to give an admissible saving for generic $n_j$. The contribution of the exceptional values of $n_j$ is easy to estimate thanks to the explicit form of the phase. Note also that averaging over $h_1,h_2,h_3$ trivially introduces a factor $(ABC)x^{-8/9}\asymp x^{1/9}$ instead of $H_1H_2H_3\asymp x^{64/189}$, which is much smaller than the latter. 

Consider then the terms with $x^{1/27}\ll R\ll x^{69/350}$. We begin by treating the double $(n_1,n_2)$-sum using the two-dimensional B-process followed by an application of the Poisson summation formula to the $n_3$-sum. This leads us to an involved analysis of stationary points of a multidimensional integral. Such an analysis shows that the resulting integral is negligibly small unless the dual variables $(\ell_1,\ell_2,\ell_3)$ satisfy the estimate
\begin{align*}
\left|G_{(r_1,r_2,r_3)}(w_0,1)-\frac{(A\ell_1,B\ell_2)\cdot w_0+C\ell_3}X\right|\ll R^{-1/2}+\frac{R^3}{X^2}.
\end{align*}
Here, given a pair $(\ell_1,\ell_2)$ of integers, we have set $w_0=w_0(\ell_1,\ell_2)\in\R^2$ be so that $\nabla G_{(r_1,r_2,r_3)}(w_0,1)=(A\ell_1,B\ell_2)/X$, where 
\[
G_{(r_1,r_2,r_3)}(u,v,1):=(uv)^{2/3}\left(\frac{r_1}u+\frac{r_2}v+r_3\right).
\] 
Also, we have written $r_1:=Xh_1/A$, $r_2:=Xh_2/B$, and $r_3:=Xh_3/C$. 

Estimating the number of triples $(\ell_1,\ell_2,\ell_3)$ satisfying this inequality is a simple exercise in harmonic analysis. To finish the argument we bound the contribution from these triples by estimating the integral either by absolute values (when $R\ll x^{1/9+1/600}$) or by the second derivative test (when $R\gg x^{1/9+1/600}$) and then estimating else everything trivially using the triangle inequality. 

\section{Organisation of the article}

\noindent In Section $7$ we recall the main tools used in the proof. In Section $8$ we prove an auxiliary lattice point counting result that is used in Section $11.3$. Section $9$ contains a reduction of the one-dimensional sum with a sharp cut-off to a smoothed three-dimensional sum. Sections $10$ and $11$ deal with the cases where the $c$-variable\footnote{Recall that $C=\max\{A,B,C\}$.} ($c\sim C$) is large ($C\gg x^{101/300}$) and small $(x^{1/3}\ll C\ll x^{101/300})$, respectively. The final section combines these estimates to prove Theorem \ref{exp_sum}.

\section{Notation}

\noindent We use standard asymptotic notation. If $f$ and $g$ are complex-valued functions defined on some set, say $\mathcal G$, then we write $f\ll g$ to signify that $|f(x)|\leqslant C|g(x)|$ for all $x\in\mathcal G$ for some implicit constant $C\in\mathbb R_+$. The notation $O(g)$ denotes a quantity that is $\ll g$, and $f\asymp g$ means that both $f\ll g$ and $g\ll f$. We write $f=o(g)$ if $g$ never vanishes in $\mathcal G$ and $f(x)/g(x)\longrightarrow 0$ as $x\longrightarrow\infty$. Moreover, we write $f\sim g$ if $f(x)/g(x)\longrightarrow 1$ as $x\longrightarrow\infty$ (this should not be confused with the notation $\ell\sim L$ used also for $L\leq \ell\leq 2L$ in this paper). The letter $\varepsilon$ denotes a positive real number, whose value can be fixed to be arbitrarily small, and whose value can be different in different instances in a proof unless stated otherwise. All implicit constants are allowed to depend on $\varepsilon$, on the implicit constants appearing in the assumptions of theorem statements, and on anything that has been fixed. When necessary, we will use subscripts $\ll_{\alpha,\beta,...},O_{\alpha,\beta,...}$, etc. to indicate when implicit constants are allowed to depend on quantities $\alpha,\beta,...$. 

We denote the gradient\footnote{At some places function $f(y_1,y_2,y_3)$ is restricted to the subspace $\{(y_1,y_2,1):\,y_1,y_2\in\R\}$. In this case we interpret $\nabla f=(\partial_{y_1}f(y_1,y_2,1),\partial_{y_2}f(y_1,y_2,1))$. A similar convention also applies for the Hessian $H_f$.} of the function $f(y_1,y_2,y_3)$ by $\nabla f$. Let us also write $\partial_j:=\partial/\partial y_j$ for all $j\in\{1,2,3\}$. For $h=(h_1,h_2,h_3)\in\R^3$ we write $D_h:=h\cdot\nabla:=h_1\partial/\partial y_1+h_2\partial/\partial y_2+h_3\partial/\partial y_3$. The inner product of two vectors $u=(u_1,...,u_n)\in\R^n$ and $v=(v_1,...,v_n)\in\R^n$ is given by $u\cdot v:=u_1v_1+\cdots+u_nv_n$. Also, for $n=(n_1,...,n_\ell)\in\R^\ell$ and $N=(N_1,...,N_\ell)\in(0,\infty)^\ell$ we write $n/N$ for $(n_1/N_1,...,n_\ell/N_\ell)$. Finally, we write $1_\mathcal A(x)$ for the indicator function of a set $\mathcal A$, $U^c$ for the complement of a set $U$ relative to the ambient space, $\text{dist}(x,U)$ for the distance from a point $x$ to a set $U$, and $H_f$ for the Hessian of the function $f$. 

\section{Acknowledgements}
\noindent The author was supported by the Finnish Cultural Foundation and the Emil Aaltonen Foundation. He thanks J\"orn Steuding for additional references. 

\section{AI disclosure}

\noindent The main ideas and the overall proof structure are due to the author. ChatGPT was used to identify relevant literature, to perform numerical computations, and to proofread the manuscript. ChatGPT was also used to identify all the assumptions needed for Lemma \ref{Lattice_point_count} to hold and to develop some of the technical arguments in Section $11.3$ based on author's initial sketch. After this preprint was written, the author prompted ChatGPT to ascertain whether the exponent $1-1/800$ in Theorem \ref{Main_theorem} can be improved just by optimising the argument developed in this paper without introducing any new ideas, see Remark \ref{remark} (2).

\section{Preliminaries}

\subsection{Decomposition of the ternary divisor function}
We use a smooth dyadic partition of unity as in \cite[Section 3]{Topacogullari}. Choose a smooth non-increasing function $v$ on $(0,\infty)$ with $v(u)=1$ for $0<u\leq 1$ and $v(u)=0$ for $u\geq 2$. Define 
\[
h_X(u):=v\left(\frac uX\right)-v\left(\frac{2u}X\right).
\] 
Then, for every $u>0$,
\[
\text{supp }h_X\subset\left[\frac X2,2X\right],\,h_X^{(\nu)}(u)\ll_\nu X^{-\nu},\,\text{and }\sum_{X\,\text{dyadic}}h_X(u)=1.
\]
Therefore 
\begin{align}\label{decomposition}
\sum_{m\leq x}d_3(m)e\left(\frac32 m^{2/3}\right)=\sum_{A,B,C\,\text{dyadic}}\sum_{abc\leq x}h_A(a)h_B(b)h_C(c)e\left(\frac32(abc)^{2/3}\right).
\end{align}

Note that the derivatives of $h_{ABC}(a,b,c):=h_A(a)h_B(b)h_C(c)$ satisfy
\[
\frac{\partial^{\nu_1+\nu_2+\nu_3}}{\partial a^{\nu_1}\partial b^{\nu_2}\partial c^{\nu_3}}h_{ABC}(a,b,c)\ll_{\nu_1,\nu_2,\nu_3}A^{-\nu_1}B^{-\nu_2}C^{-\nu_3}.
\]
Furthermore we may focus on the case where $ABC\asymp x$ and $A\leq B\leq C$. Clearly we have the estimates $A\ll x^{1/3}$, $AB^2\ll x$, and $AB\ll x^{2/3}$. 

\subsection{Multidimensional van der Corput A- and B-processes}

We recall the multidimensional version of van der Corput's B-process due to Sargos \cite[Theorem 5.2]{Sargos} that we will use in the sequel.

\begin{prop}\label{Sargos_B}
Let $\Omega$ be a connected open subset of $\R^p$, let $f\in C^k(\Omega,\R)$, where $k\geq p+5$ is a fixed integer, and $\chi\in C_0^k(\Omega,\C)$. Let $T,M_1,...,M_p$ be sufficiently large real numbers. Suppose that   
\[
|\det H_f(x)|\geq\delta
\]
for some $0<\delta\leq 1$ for all $x\in\Omega$. This implies that the signature of $H_f(x)$ is constant over $\Omega$ and equals $(p^+,p^-)$. Set $\sigma=p^+-p^-$.

Suppose also that 
\[
|\partial^\alpha f(x)|\leq C\quad\text{and}\quad |\partial^\alpha\chi(x)|\leq C
\]
for all $2\leq|\alpha|\leq k$ and $0\leq|\alpha|\leq k$, respectively, and $x\in\Omega$ for some fixed constant $C\geq 2$ and $\Omega\subset a+[0,2C]^p$ for some $a\in\R^p$. Let $K$ be the support of $\chi$ and suppose that $d(K,\Omega^c)\geq 1/3C$. 

Suppose that $\nabla f:\Omega\longrightarrow\R^p$ is injective. Set $U=\nabla f(\Omega)$ and define $\omega:U\longrightarrow\Omega$ as the inverse map of $\nabla f$. Now define $f^*(y):=f(\omega(y))- y\cdot\omega(y)$. Set $N_j=T/M_j$ for all $j=1,...,p$ and 
\[
R_0=\frac{M_1\cdots M_p}{T^p}\sum_{n/N\in \nabla f(\Omega)}1,
\]
where $n/N:=(n_1/N_1,...,n_p/N_p)$.

Then 
\begin{align*}
&\sum_{m\in\Z^p}\chi\left(\frac{m_1}{M_1},...,\frac{m_p}{M_p}\right)e\left(Tf\left(\frac{m_1}{M_1},...,\frac{m_p}{M_p}\right)\right) \\
&\qquad\qquad=\frac{M_1\cdots M_p}{T^{p/2}}e^{i\pi\sigma/4}\sum_{n\in\Z^p}\frac{\chi\left(\omega\left(\frac nN\right)\right)}{|\det H_f(\omega(n/N))|^{1/2}}e\left(T f^*\left(\frac nN\right)\right) \\
&\qquad\qquad\qquad\qquad+O_{p,k,C}\left(R_0T^{(p-1)/2}\delta^{-2}+\frac{R_0T^p}{(T\delta^6)^{k-1}}+\left(\prod_{j=1}^p(T+M_j)\right)(T\delta^2)^{-(k-1)}\right).
\end{align*}
\end{prop}

\noindent We will also use the following multidimensional version of the A-process due to Graham and Kolesnik \cite[Lemma 6.1]{Graham--Kolesnik}. 

\begin{prop}\label{GK_A}
Suppose that $\mathscr D$ and $\mathscr Q$ are finite subsets of $\R^k$. Assume further that $\xi(n)$ is a function supported on $\mathscr D$ and $\eta(q)$ is a function on $\mathscr Q$ such that $\sum_q \eta(q)=1$. Define
\begin{align*}&\mathscr D':=\left\{n\in\R^k:\,n+q\in\mathscr D\,\text{for some }q\in\mathscr Q\right\}, \quad \mathscr Q':=\{h=q-r:\,q,r\in\mathscr Q\},\\
&\qquad\qquad\text{and } a(h):=\sum_{\substack{q,r\in\mathscr Q\\
q-r=h}}\eta(q)\overline{\eta(r)}.
\end{align*}
Then we have
\[
\left|\sum_n\xi(n)\right|^2\leq |\mathscr D'|\sum_{h\in\mathscr Q'}a(h)\sum_n\xi(n+h)\overline{\xi(n)}.
\]
\end{prop}

\subsection{Exponential integrals}

We recall the following special case of the multidimensional stationary phase approximation \cite[Lemma 4.2]{Sargos}. Here we retain the hypothesis on $f,\Omega$, and the notation for $U,\omega,f^*,$ and $\sigma$ of Proposition \ref{Sargos_B} with $k=3\ell+1\geq p+5$.

\begin{lemma}\label{Stationary_phase}
Let $\chi\in C_0^{2\ell}(\Omega,\C)$ satisfy $|\partial^\beta\chi(x)|\leq C$ for $0\leq|\beta|\leq 2\ell$ and $x\in\Omega$. Let $\xi\in U$ be such that
\[
C_2:=\text{sup}_{\substack{x\in\Omega\\
x\neq \omega(\xi)}}\frac{\|x-\omega(\xi)\|}{\|f'(x)-\xi\|}<\infty.
\]
Then, for any real $\tau>1$, we have 
\[
\int\chi(x)e\left(\tau(f(x)-\langle x,\xi\rangle)\right)\,\mathrm d x=\frac{e^{i\pi\sigma/4}\chi(\omega(\xi))e(\tau f^*(\xi))}{|\det H_f(\omega(\xi))|^{1/2}\tau^{p/2}}+O\left(\tau^{-p/2-1}+\tau^{-\ell}\right).
\]
\end{lemma}
\noindent We also recall the second derivative test \cite[Section 5.1]{Huxley}.

\begin{lemma}\label{Second_der_test}
Let $a,b\in\R$ with $a<b$, let $\lambda\in\R_+$, and let $f$ be a real-valued continuously differentiable function on $(a,b)$ such that $|f''(x)|\geq\lambda>0$ for $x\in(a,b)$. Also, let $g$ be a complex-valued continuously differentiable function on the interval $[a,b]$, and let $G\in\R_+$ be such that $g(x)\ll G$ for $x\in[a,b]$. Then
\[
\int\limits_a^b g(x)e(f(x))\,\mathrm d x\ll\frac G{\sqrt{\lambda}}+\frac1{\sqrt\lambda}\int\limits_a^b|g'(x)|\,\mathrm d x. 
\]
\end{lemma}
\noindent We also need the second derivative estimate for exponential sums.
\begin{lemma}\label{VdC}
Let $f$ be a real-valued $C^2$-function on an interval $I$ and suppose that $|f''(x)|\asymp\lambda>0$ for $x\in I$. Then we have
\[
\sum_{m\in I\cap\Z}e(f(m))\ll|I|\sqrt\lambda+\frac1{\sqrt\lambda},
\]
where $|I|$ denotes the length of the interval $I$. 
\end{lemma}

\section{A lattice point counting result}

\noindent In this section we establish the following counting result that is used in subsection \ref{high_range}. 

\begin{lemma}\label{Lattice_point_count}
Let $r_1,r_2,r_3$ be real numbers (not all zero) with $R=\max\{|r_1|,|r_2|,|r_3|\}\gg x^{1/27}$ and define the function 
\[
G_{(r_1,r_2,r_3)}(u,v,1):=(uv)^{2/3}\left(\frac{r_1}u+\frac{r_2}v+r_3\right).
\]
Let $A,B,C$ be positive integers satisfying $ABC\asymp x$, $A\leq B\leq C\ll x^{101/300}$, and write $X=(ABC)^{1/3}$. Let $\Omega$ be a connected open subset of $(0,\infty)^2$ on which the gradient of $G_{(r_1,r_2,r_3)}$ is injective and both singular values of $H_{G_{(r_1,r_2,r_3)}}$ are $\asymp R$. Put $U=\nabla(G_{(r_1,r_2,r_3)}/R)(\Omega)$. For $(A\ell_1/XR,B\ell_2/XR)\in U$, let $w_0=w_0(\ell_1,\ell_2)\in\R^2$ be such that $\nabla G_{(r_1,r_2,r_3)}(w_0)=(A\ell_1/X,B\ell_2/X)$. Let $c_1,c_2$ be positive absolute constants and $\Delta>0$ be a parameter. Then we have  
\begin{align*}
&\#\bigg\{(\ell_1,\ell_2,\ell_3)\in\Z^3:\,\left(\frac{A\ell_1}{XR},\frac{B\ell_2}{XR}\right)\in U,\,\text{dist}\left(\left(\frac{A\ell_1}{XR},\frac{B\ell_2}{XR}\right),U^c\right)\geq c_1,\\
&\qquad\qquad\qquad\qquad\qquad\left|G_{(r_1,r_2,r_3)}(w_0,1)-\frac{(A\ell_1,B\ell_2)\cdot w_0+C\ell_3}X\right|\leq c_2\Delta\bigg\}\ll_{c_1,c_2,U} R^2\Delta+\frac R\Delta.
\end{align*}
\end{lemma}

\begin{proof}
For $z\in U$, let $w_0(z)\in\Omega$ be the unique solution to $\nabla G_{(r_1,r_2,r_3)}(w_0(z),1)=Rz$. For simplicity, set 
\[
y:=\left(\frac{A\ell_1}{XR},\frac{B\ell_2}{XR}\right) \quad \text{and} \quad h_R(z):=\frac{G_{(r_1,r_2,r_3)}(w_0(z),1)}R-z\cdot w_0(z).
\]
Then $\nabla h_R(z)=-w_0(z)$ and $H_{h_R}(z)=-R(H_{G_{(r_1,r_2,r_3)}}(w_0(z),1))^{-1}$. From these it follows that $\nabla h_R$ is injective and $|\det H_{h_R}|\asymp 1$.

We observe that 
\[
\left|G_{(r_1,r_2,r_3)}(w_0,1)-\frac{(A\ell_1,B\ell_2)\cdot w_0+C\ell_3}X\right|\leq c_2\Delta \iff \left|\ell_3-\frac{XR}Ch_R(y)\right|\leq\frac{c_2X\Delta}C. 
\]
Let 
\begin{align*}
w(x):=\begin{cases}
\left(\frac{\sin(\pi x)}{\pi x}\right)^2 &\text{if } x\neq 0 \\
1 &\text{if } x=0
\end{cases} \quad \text{so that}\quad \widehat w(\xi)=\max\{1-|\xi|,0\}.
\end{align*}
Let $V$ be a smooth, compactly supported function that is identically one in the region
\[
\left\{(\ell_1,\ell_2)\in\R^2:\,\left(\frac{A\ell_1}{XR},\frac{B\ell_2}{XR}\right)\in U,\,\text{dist}\left(\left(\frac{A\ell_1}{XR},\frac{B\ell_2}{XR}\right),U^c\right)\geq c_1\right\}.
\]
Then we have
\begin{align*}
&\#\bigg\{(\ell_1,\ell_2,\ell_3)\in\Z^3:\,\left(\frac{A\ell_1}{XR},\frac{B\ell_2}{XR}\right)\in U,\,\text{dist}\left(\left(\frac{A\ell_1}{XR},\frac{B\ell_2}{XR}\right),U^c\right)\geq c_1,\\&\qquad\qquad\qquad\qquad\qquad\left|G_{(r_1,r_2,r_3)}(w_0,1)-\frac{(A\ell_1,B\ell_2)\cdot w_0+C\ell_3}X\right|\leq c_2\Delta\bigg\} \\
&\qquad\qquad\qquad\qquad\qquad\qquad\ll\sum_{\substack{\ell_1,\ell_2\in\Z\\
y\in U}}V(y)\sum_{\ell_3\in\Z}w\left(\frac C{2c_2X\Delta}\left(\ell_3-\frac{XR}Ch_R(y)\right)\right).
\end{align*}
By applying the Poisson summation formula to the $\ell_3$-sum and using the triangle inequality we have
\begin{align*}
&\#\bigg\{(\ell_1,\ell_2,\ell_3)\in\Z^3:\,\left(\frac{A\ell_1}{XR},\frac{B\ell_2}{XR}\right)\in U,\,\text{dist}\left(\left(\frac{A\ell_1}{XR},\frac{B\ell_2}{XR}\right),U^c\right)\geq c_1,\\&\qquad\qquad\qquad\qquad\qquad\left|G_{(r_1,r_2,r_3)}(w_0,1)-\frac{(A\ell_1,B\ell_2)\cdot w_0+C\ell_3}X\right|\leq c_2\Delta\bigg\} \\
&\qquad\qquad\qquad\qquad\qquad\qquad\ll_{c_1,c_2}\frac{X\Delta}C\sum_{|j|\leq C/2c_2X\Delta}\left|\sum_{\substack{\ell_1,\ell_2\in\Z\\
y\in U}}V(y)e\left(\frac{jXR}Ch_R(y)\right)\right|.
\end{align*}
As the set $U$ is bounded, the number of pairs $(\ell_1,\ell_2)\in\Z^2$ such that $y\in U$ is $\ll (XR)^2/AB$. Thus, the term with $j=0$ contributes
\[
\ll_{c_1,c_2}\frac{X\Delta}C\cdot\frac{XR}A\cdot\frac{XR}B=R^2\Delta. 
\]
For the terms with $j\neq 0$ we apply Proposition \ref{Sargos_B} on the set $U$ with the choices $p=2$, $k=7$, $M_1=XR/A$, $M_2=XR/B$, $T=|j|XR/C$, $f=\text{sgn}(j)h_R$, and $\chi=V$. Note that then $N_1=|j|A/C$ and $N_2=|j|B/C$. Now the resulting main term is
\[
\ll\frac{M_1M_2}T\cdot N_1N_2=\frac{|j|XR}C
\]
and the error terms from the application of Proposition \ref{Sargos_B} are easily seen to be $\ll 1$. Thus the terms with $j\neq 0$ contribute
\[
\ll\frac{X\Delta}C\cdot\frac{XR}C\sum_{1\leq j\leq C/2c_2X\Delta}|j|\ll_{c_2}\frac R\Delta. 
\]
This completes the proof. 
\end{proof}

\section{Initial reductions}

\noindent We now start the proof of Theorem \ref{exp_sum}. Note that the inner sum in (\ref{decomposition}) is empty for $ABC>8x$. Using the truncated Perron formula the inner sum in (\ref{decomposition}) can be written as
\begin{align*}
\frac1{2\pi i}\int\limits_{-(ABC)^{1/5}}^{(ABC)^{1/5}}\left(\frac{x}{ABC}\right)^{1+it}\sum_{a,b,c\in\Z}v_1\left(\frac aA\right)v_2\left(\frac bB\right)v_3\left(\frac cC\right)e\left(\frac32(abc)^{2/3}-\frac t{2\pi}\log\left(\frac{abc}{ABC}\right)\right)\frac{\mathrm d t}{1+it}+O_\eps\left(x^{4/5+\eps}\right)
\end{align*}
with $v_j(u)=h_{A_j}(A_ju)$ (when $ABC\leq x/8$) or $v_j(u)=h_{A_j}(A_ju)/u$ (when $x/8<ABC\leq 8x$), where $(A_1,A_2,A_3)=(A,B,C)$. 

Therefore we have 
\begin{align}\label{Intermediate_estimate}
&\sum_{m\leq x}d_3(m)e\left(\frac32m^{2/3}\right) \\
&\ll_\eps x^\eps\sum_{\substack{A,B,C\\
\text{dyadic}\\
ABC\leq 8x}}\max_{|t|\leq (ABC)^{1/5}}\left|\sum_{a,b,c\in\Z}v_1\left(\frac aA\right)v_2\left(\frac bB\right)v_3\left(\frac cC\right)e\left(\frac32(abc)^{2/3}-\frac{t}{2\pi}\log\left(\frac{abc}{ABC}\right)\right)\right|+x^{4/5+\eps}. \nonumber
\end{align}
Hence, we are led to estimate the exponential sum
\[
\sum_{a,b,c}v_1\left(\frac aA\right)v_2\left(\frac bB\right)v_3\left(\frac cC\right)e\left(\frac32(abc)^{2/3}-\frac{t}{2\pi}\log\left(\frac{abc}{ABC}\right)\right)
\]
with $ABC\leq 8x$ uniformly in $|t|\ll x^{1/5}$. We will focus on the most difficult range $ABC\asymp x$. We may assume that $A\leq B\leq C$. In the following two sections we treat the cases $C\gg x^{101/300}$ and $x^{1/3}\ll C\ll x^{101/300}$ separately.



\section{The range $C\gg x^{101/300}$}

\noindent Assume first that $C\gg x^{101/300}$. In this case we will show that
\[
\sum_{a,b,c}v_1\left(\frac aA\right)v_2\left(\frac bB\right)v_3\left(\frac cC\right)e\left(\frac32(abc)^{2/3}-\frac{t}{2\pi}\log\left(\frac{abc}{ABC}\right)\right)\ll_\eps x^{499/600+\eps},
\] 
uniformly in $|t|\ll x^{1/5}$.
 
By the Poisson summation formula we have
\begin{align*}
&\sum_{a,b,c\in\Z}v_1\left(\frac aA\right)v_2\left(\frac bB\right)v_3\left(\frac cC\right)e\left(\frac32(abc)^{2/3}-\frac t{2\pi}\log\left(\frac{abc}{ABC}\right)\right) \\
&=\sum_{a,b\in\Z}v_1\left(\frac aA\right)v_2\left(\frac bB\right)\sum_{c\in\Z} v_3\left(\frac cC\right)e\left(\frac32(abc)^{2/3}-\frac t{2\pi}\log\left(\frac{abc}{ABC}\right)\right)\\
&=C\sum_{a,b\in\Z}v_1\left(\frac aA\right)v_2\left(\frac bB\right)\sum_{c\in\Z}\int\limits_\R  v_3(y)e\left(\frac32(abCy)^{2/3}-\frac t{2\pi}\log\left(\frac{aby}{AB}\right)-cCy\right)\,\mathrm d y.
\end{align*}
For simplicity, let us set
\[
\phi_t(y):=\frac32(abCy)^{2/3}-\frac t{2\pi}\log\left(\frac{aby}{AB}\right)-cCy.
\]
It is easy to see that the stationary point $y_0$ for $\phi_0$ (i.e. $\phi_0'(y_0)=0)$ equals
\[
y_0=\frac{a^2b^2}{c^3C}. 
\]
The stationary point $y_t$ for $\phi_t$ satisfies the equation
\[
(abC)^{2/3}y_t^{-1/3}-\frac{t}{2\pi y_t}-cC=0.
\]
Note that we have $|y_t-y_0|\ll |t|x^{-2/3}$ as $\phi_t'(y_0)=-t/2\pi y_0$ and $|\phi_t''|\asymp x^{2/3}$. Hence, using the Taylor expansion at $y_0$ we have   
\[
\phi_t(y_t)=\frac{a^2b^2}{2c^2}-\frac{3t}{2\pi}\log\left(\frac{ab}{(ABC)^{1/3}c}\right)+O\left(\frac{t^2}{x^{2/3}}\right).
\]
The error term in $\ll x^{-4/15}$. Note also that for $y\asymp 1$ we have
\[
\phi_t''(y)=-\frac13(abC)^{2/3}y^{-4/3}+\frac t{2\pi y^2}\asymp (ABC)^{2/3}.
\]
Let us set $K:=(AB)^{2/3}/C^{1/3}\asymp x^{2/3}/C$. Applying Lemma \ref{Stationary_phase} with the choices $p=1$, $\ell=2$, $k=7$, and $\tau=(ABC)^{2/3}$ gives 
\begin{align*}
&\sum_{a,b,c}v_1\left(\frac aA\right)v_2\left(\frac bB\right)v_3\left(\frac cC\right)e\left(\frac32(abc)^{2/3}-\frac t{2\pi}\log\left(\frac{abc}{ABC}\right)\right) \\
&=\frac C{(ABC)^{1/3}}\sum_{d\asymp AB}a_d\sum_{c\asymp K}U(d,c)e\left(\frac{d^2}{2c^2}+\frac{3t}{2\pi}\log c\right)+O\left(x^{73/100}\right),
\end{align*} 
where $|a_d|\ll_\eps x^\eps$ and $\partial U(d,c)/\partial d\ll (AB)^{-1}$ uniformly in $c$. The error term arises from the stationary phase lemma as $\ll xK(x^{-1}+x^{-1/3-4/15})\ll x^{73/100}$ as $K\ll x^{2/3-101/300}=x^{33/100}$ for $C\gg x^{101/300}$. Here the factor $(ABC)^{1/3}/\sqrt{|\phi_t''(y_t)|}\asymp 1$ from Lemma \ref{Stationary_phase} is incorporated into the weight function $U(d,c)$. More explicitly,
\[
a_d:=e\left(-\frac18-\frac{3t}{2\pi}\log\left(\frac d{(ABC)^{1/3}}\right)\right)\sum_{ab=d}v_1\left(\frac aA\right)v_2\left(\frac bB\right) \quad \text{and} \quad U(d,c):=\frac{(ABC)^{1/3}v_3(y_t)}{|\phi_t''(y_t)|^{1/2}},
\]
with the convention $\phi_t(y)=\frac32(dCy)^{2/3}-\frac t{2\pi}\log(dy/AB)-cCy$ and $y_t$ is the stationary point of this function. 

By the Cauchy--Schwarz inequality we have
\begin{align*}
&\left|\sum_{d\asymp AB}a_d\sum_{c\asymp (AB)^{2/3}/C^{1/3}}U(d,c)e\left(\frac{d^2}{2c^2}+\frac{3t}{2\pi}\log c\right)\right| \\
&\leq\left(\sum_{d\asymp AB}|a_d|^2\right)^{1/2}\left(\sum_{d\asymp AB}\left|\sum_{c\asymp (AB)^{2/3}/C^{1/3}}U(d,c)e\left(\frac{d^2}{2c^2}+\frac{3t}{2\pi}\log c\right)\right|^2\right)^{1/2}.
\end{align*}
The first factor on the right-hand side is clearly $\ll_\eps x^\eps\sqrt{AB}$. Let us focus on the latter factor on the right-hand side. By opening the absolute square and exchanging the order of summation we have
\begin{align*}
&\sum_{d\asymp AB}\left|\sum_{c\asymp K}U(d,c)e\left(\frac{d^2}{2c^2}+\frac{3t}{2\pi}\log c\right)\right|^2 \\
&=\sum_{c_1\asymp K}\sum_{c_2\asymp K}\sum_{d\asymp AB}U(d,c_1)U(d,c_2)e\left(\frac{d^2}2\left(\frac1{c_1^2}-\frac1{c_2^2}\right)+\frac{3t}{2\pi}\log\left(\frac{c_1}{c_2}\right)\right).
\end{align*}
The diagonal terms $c_1=c_2$ contribute trivially $\ll KAB$. 

For $c_1\neq c_2$ we have
\[
\left|\frac1{c_1^2}-\frac1{c_2^2}\right|\asymp\frac{|c_1-c_2|}{K^3}.
\]
Therefore, for $c_1\neq c_2$, using Lemma \ref{VdC} and partial summation we have
\begin{align*}
\sum_{d\asymp AB}U(d,c_1)U(d,c_2)e\left(\frac{d^2}2\left(\frac1{c_1^2}-\frac1{c_2^2}\right)+\frac{3t}{2\pi}\log\left(\frac{c_1}{c_2}\right)\right)\ll AB\sqrt{\frac{|c_1-c_2|}{K^3}}+\sqrt{\frac{K^3}{|c_1-c_2|}}.
\end{align*}
Therefore
\begin{align*}
&\sum_{c_1\asymp K}\sum_{\substack{c_2\asymp K\\ c_1\neq  c_2}}\sum_{d\asymp AB}U(d,c_1)U(d,c_2)e\left(\frac{d^2}2\left(\frac1{c_1^2}-\frac1{c_2^2}\right)+\frac{3t}{2\pi}\log\left(\frac{c_1}{c_2}\right)\right) \\
&\ll K\sum_{1\leq h\ll K}\left(AB\sqrt{\frac h{K^3}}+\sqrt{\frac{K^3}{h}}\right)\ll KAB+K^3\ll KAB.
\end{align*}
Thus we have shown that 
\[
\sum_{d\asymp AB}\left|\sum_{c\asymp K}U(d,c)e\left(\frac{d^2}{2c^2}+\frac{3t}{2\pi}\log c\right)\right|^2\ll KAB.
\]
We conclude that 
\begin{align*}
&\sum_{a,b,c}v_1\left(\frac aA\right)v_2\left(\frac bB\right)v_3\left(\frac cC\right)e\left(\frac32(abc)^{2/3}-\frac t{2\pi}\log\left(\frac{abc}{ABC}\right)\right) \\
&\ll\frac C{(ABC)^{1/3}}\sqrt{AB}\sqrt{KAB}+x^{73/100}\ll AB\sqrt C+x^{73/100}.  
\end{align*}
Recalling (\ref{Intermediate_estimate}) we have
\begin{align*}
\sum_{a,b,c}v_1\left(\frac aA\right)v_2\left(\frac bB\right)v_3\left(\frac cC\right)e\left(\frac32(abc)^{2/3}-\frac{t}{2\pi}\log\left(\frac{abc}{ABC}\right)\right)\ll_\eps x^{73/100}+x^\eps AB\sqrt C\ll_\eps x^{499/600+\eps},
\end{align*}
where the last estimate follows as $C\gg x^{101/300}$. This proves the required estimate in this range. 

\section{The range $x^{1/3}\ll C\ll x^{101/300}$}

\noindent In the complementary range $x^{1/3}\ll C\ll x^{101/300}$ we start by applying the three-dimensional A-process. It is useful to note that, as $A\leq B\leq C$, we have 
\[
A\gg\frac x{C^2}\gg x^{98/300} \quad\text{and}\quad B\gg\left(\frac xC\right)^{1/2}\gg x^{199/600}. 
\] 

\subsection{Application of the A-process}

Let $H_1=\lfloor x^{4/21}\rfloor$, $H_2=\lfloor x^{1/9}\rfloor$, and $H_3=\lfloor x^{1/27}\rfloor$. We apply Proposition \ref{GK_A} with the choices
\begin{align*}
&\mathscr D=\{(a,b,c):\,a\sim A,\,b\sim B,\,c\sim C\},\quad \mathscr Q=\{(q_1,q_2,q_3)\in\Z^3:\,1\leq q_1\leq H_1,\,1\leq q_2\leq H_2,\,1\leq q_3\leq H_3\},\\
&\xi(a,b,c)=\begin{cases}
v_1\left(\frac aA\right)v_2\left(\frac bB\right)v_3\left(\frac cC\right)e\left(\frac32(abc)^{2/3}+\frac t{2\pi}\log\left(\frac{abc}{ABC}\right)\right) & \text{if }(a,b,c)\in\mathscr D\\
0 & \text{otherwise},
\end{cases} \\
&\text{and}\qquad\eta(q_1,q_2,q_3)=\frac1{|\mathscr Q|}1_{\mathscr Q}(q_1,q_2,q_3). 
\end{align*}
Here $v_j$'s are non-negative smooth weight functions supported in the interval $[1/2,2]$. Note that $|\mathscr D'|\ll x$ and $\mathscr Q'=\{(h_1,h_2,h_3)\in\Z^3:\,|h_j|<H_j\,\text{for all }j\in\{1,2,3\}\}$. We also have 
\[
a(h_1,h_2,h_3)=\frac1{|\mathscr Q|}\prod_{j=1}^3\left(1-\frac{|h_j|}{H_j}\right).
\]
Clearly
\[
0\leq a(h_1,h_2,h_3)\leq\frac1{|\mathscr Q|}\quad\text{and}\quad|\mathscr Q|=H_1H_2H_3\asymp x^{64/189}.
\]
Let us write $f(y_1,y_2,y_3):=\frac32(y_1y_2y_3)^{2/3}$. Using the above and taking absolute values, Proposition \ref{GK_A} gives
\begin{align}\label{prel_est}
&\left|\sum_{a,b,c}v_1\left(\frac aA\right)v_2\left(\frac bB\right)v_3\left(\frac cC\right)e\left(\frac32(abc)^{2/3}-\frac t{2\pi}\log\left(\frac{abc}{ABC}\right)\right)\right|^2 \\
&\ll x^{125/189}\sum_{\substack{h_1,h_2,h_3\in\Z \nonumber\\
|h_j|<H_j}}\bigg|\sum_{n_1,n_2,n_3}v_1\left(\frac{n_1}A\right)v_2\left(\frac{n_2}B\right)v_3\left(\frac{n_3}C\right)v_1\left(\frac{n_1+h_1}A\right)v_2\left(\frac{n_2+h_2}B\right)v_3\left(\frac{n_3+h_3}C\right)\\
&\times e\left(f(n_1+h_1,n_2+h_2,n_3+h_3)-f(n_1,n_2,n_3)+\frac t{2\pi}\log\left(\frac{(n_1+h_1)(n_2+h_2)(n_3+h_3)}{n_1n_2n_3}\right)\right)\bigg| \nonumber
\end{align} 
Set $X=(ABC)^{1/3}$ and define 
\[
r_1:=\frac{Xh_1}A,\quad r_2:=\frac{Xh_2}B,\quad r_3:=\frac{Xh_3}C,\quad\text{and}\quad R:=\max\{|r_1|,|r_2|,|r_3|\}. 
\]
Let us note the bounds $|r_1|\ll x^{4/21+1/150}=x^{69/350}$, $|r_2|\ll x^{1/9+1/600}$, and $|r_3|\ll x^{1/27}$.

In the case $h_1=h_2=h_3=0$ the inner sum is $\ll x$ by estimating trivially and so the zero shift contributes $\ll x^{314/189}\ll x^{5/3-1/600}$ to (\ref{prel_est}). For $R\neq 0$ we distinguish two cases depending on the size of $R$.

\subsection{Small shifts} The purpose of this section is to show that 
\begin{align*}
&x^{125/189}\sum_{\substack{h_1,h_2,h_3\in\Z \nonumber\\
|h_j|<H_j\\
0<R\ll x^{1/27}}}\bigg|\sum_{n_1,n_2,n_3}v_1\left(\frac{n_1}A\right)v_2\left(\frac{n_2}B\right)v_3\left(\frac{n_3}C\right)v_1\left(\frac{n_1+h_1}A\right)v_2\left(\frac{n_2+h_2}B\right)v_3\left(\frac{n_3+h_3}C\right)\\
&\times e\left(f(n_1+h_1,n_2+h_2,n_3+h_3)-f(n_1,n_2,n_3)+\frac t{2\pi}\log\left(\frac{(n_1+h_1)(n_2+h_2)(n_3+h_3)}{n_1n_2n_3}\right)\right)\bigg|\ll x^{314/189}.
\end{align*}
For $h=(h_1,h_2,h_3)$ recall the definition $D_h=h_1\partial_{y_1}+h_2\partial_{y_2}+h_3\partial_{y_3}$. For fixed $y,h\in\R^3$ consider the function $g(s):=f(y+hs)$ for $s\in[-1/2,1/2]$. It is easy to see that $g^{(\nu)}(s)=D_h^\nu f(y+sh)$ for every $\nu\geq 1$. Expanding $g$ as a Taylor series at $0$ gives
\[
g(s)=\sum_{j=0}^\infty\frac{s^j}{j!}D_h^jf(y).
\]
Therefore
\begin{align*}
f\left(y+\frac h2\right)-f\left(y-\frac h2\right)&=g\left(\frac12\right)-g\left(-\frac12\right)\\
&=D_hf(y)+\frac1{24}D_h^3f(y)+O\left(\frac{R^5}{X^3}\right).
\end{align*}
We also have 
\[
\log\left(\frac{n_j+h_j}{n_j}\right)=\frac{h_j}{n_j}-\frac{h_j^2}{2n_j^2}+O\left(\frac{|h_j|^3}{A_j^3}\right)
\]
and 
\[
\frac{h_j}{n_j+h_j/2}=\frac{h_j}{n_j}-\frac{h_j^2}{2n_j^2}+O\left(\frac{|h_j|^3}{A_j^3}\right).
\]
Write
\begin{align*}
& G_{(r_1,r_2,r_3)}(y_1,y_2,y_3):=D_{(r_1,r_2,r_3)}f\left(y_1,y_2,y_3\right) \\
&\text{and } Q_{(r_1,r_2,r_3)}(y_1,y_2,y_3):=\frac1{24}D_{(r_1,r_2,r_3)}^3f\left(y_1,y_2,y_3\right)+\frac t{2\pi}\left(\frac{r_1}{y_1}+\frac{r_2}{y_2}+\frac{r_3}{y_3}\right).
\end{align*}
Hence,
\begin{align*}
&f(n+h)-f(n)+\frac t{2\pi}\log\left(\frac{(n_1+h_1)(n_2+h_2)(n_3+h_3)}{n_1n_2n_3}\right) \\
&=G_h\left(n+\frac h2\right)+Q_h\left(n+\frac h2\right)+O\left(\frac{R^5}{X^3}+\frac{|t|R^3}{A^3}\right).
\end{align*}
By the assumptions the error terms contribute $\ll x^{-1/70}$ as does the middle term $Q_h(n+h/2)$ when $R\ll x^{1/27}$. Thus using partial summation it suffices to estimate the sum
\[
\sum_{n_j\in\Z}W_{(A,B,C)}(n_1,n_2,n_3,h_1,h_2,h_3)e\left(G_{(h_1,h_2,h_3)}\left(n_1+\frac{h_1}2,n_2+\frac{h_2}2,n_3+\frac{h_3}2\right)\right),
\] 
where we sum over the variable for which the corresponding $|r_j|$ is largest and we have set
\[
W_{(A,B,C)}(n_1,n_2,n_3,h_1,h_2,h_3):=v_1\left(\frac{n_1}A\right)v_2\left(\frac{n_2}B\right)v_3\left(\frac{n_3}C\right)v_1\left(\frac{n_1+h_1}A\right)v_2\left(\frac{n_2+h_2}B\right)v_3\left(\frac{n_3+h_3}C\right).
\] 

An easy computation shows that
\[
G_{(h_1,h_2,h_3)}(y_1,y_2,y_3)=(y_1y_2y_3)^{2/3}\left(\frac{h_1}{y_1}+\frac{h_2}{y_2}+\frac{h_3}{y_3}\right). 
\]
Choose a permutation $\{j,k,\ell\}$ of $\{1,2,3\}$ so that $R=X|h_j|/A_j$ (with $A_j$ corresponding to the appropriate element among $A,B,C$). Note that then $h_j\neq 0$ as $R>0$. Differentiating twice with respect to $y_j$ gives
\[
\partial_j^2\left(G_{(h_1,h_2,h_3)}(y_1,y_2,y_3)\right)=\frac29(y_k y_\ell)^{2/3}y_j^{-7/3}\left(2h_j-\left(\frac{h_k}{y_k}+\frac{h_\ell}{y_\ell}\right)y_j\right).
\]
Let $A_j,A_k,A_\ell$ be the corresponding elements among $A,B,C$. Then
\begin{align}\label{2der}
\left|\partial_j^2\left(G_{(h_1,h_2,h_3)}(y_1,y_2,y_3)\right)\right|\asymp\frac{x^{2/3}}{A_j^{3}}\left|\left(2h_j-\left(\frac{h_k}{y_k}+\frac{h_\ell}{y_\ell}\right)y_j\right)\right|.
\end{align}
For fixed $n_k, n_\ell, h_k, h_\ell$, let us consider the set 
\[
\mathcal E:=\left\{n\sim A_j:\,\left|\left(2h_j-\left(\frac{h_k}{n_k+h_k/2}+\frac{h_\ell}{n_\ell+h_\ell/2}\right)\left(n+\frac{h_j}2\right)\right)\right|\leq |h_j|x^{-1/9}\right\}.
\]
Note that for $\mathcal E$ to be non-empty we must have
\[
\left|\frac{h_k}{n_k+h_k/2}+\frac{h_\ell}{n_\ell+h_\ell/2}\right|\gg\frac{|h_j|}{A_j}
\]
as $|r_j|=R$. It then follows that the cardinality of the set $\mathcal E$ is 
\[
|\mathcal E|\ll 1+\frac{|h_j|x^{-1/9}}{|h_j|A_j^{-1}}=1+A_jx^{-1/9}.
\]
Thus estimating trivially we have
\begin{align}\label{e-sum}
\sum_{n_j\in\mathcal E}W_{(A,B,C)}(n_1,n_2,n_3,h_1,h_2,h_3)e\left(G_{(h_1,h_2,h_3)}\left(n_1+\frac{h_1}2,n_2+\frac{h_2}2,n_3+\frac{h_3}2\right)\right)\ll 1+A_jx^{-1/9}.
\end{align}
We next estimate the right-hand side of (\ref{prel_est}) by the triangle inequality with two terms where the corresponding $n_j$-variables are either in the set $\mathcal E$ or not. Let us first estimate the contribution from those triples $(n_j,n_k,n_\ell)$ with $n_j\in\mathcal E$. Using the assumption $R\ll x^{1/27}$ and (\ref{e-sum}), we have that the contribution of these terms to the right-hand side of (\ref{prel_est}) is bounded by
\begin{align*}
&\ll\frac x{|\mathscr Q|}\sum_{\substack{h_1,h_2,h_3\\
|h_1|\ll Ax^{-8/27}\\
|h_2|\ll Bx^{-8/27}\\
|h_3|\ll Cx^{-8/27}}}\left|\sum_{\substack{n_j\in\mathcal E \\
n_k\sim A_k \\
n_\ell\sim A_\ell}} e\left(f(n_1+h_1,n_2+h_2,n_3+h_3)-f(n_1,n_2,n_3)+\frac t{2\pi}\log\left(\frac{(n_1+h_1)(n_2+h_2)(n_3+h_3)}{n_1n_2n_3}\right)\right)\right| \\
&\ll x^{125/189}(ABC)x^{-8/9}\cdot(A_jA_kA_\ell) x^{-1/9}\\
&\ll x^{314/189} \\
&\ll x^{5/3-1/600},
\end{align*}
as desired. Here we have used that $ABC\asymp A_jA_kA_\ell\asymp x$. 

For the contribution from those triples $(n_j,n_k,n_\ell)$ with $n_j\not\in\mathcal E$ we will apply Lemma \ref{VdC}. Using (\ref{2der}) and estimating trivially we have that the contribution of these terms to the right-hand side of (\ref{prel_est}) is bounded by
\begin{align*}
&\ll\frac x{|\mathscr Q|}\sum_{\substack{h_1,h_2,h_3\\
|h_1|\ll Ax^{-8/27}\\
|h_2|\ll Bx^{-8/27}\\
|h_3|\ll Cx^{-8/27}}}\left|\sum_{\substack{n_j\sim A_j \\
n_j\not\in\mathcal E \\
n_k\sim A_k \\
n_\ell\sim A_\ell}} e\left(f(n_1+h_1,n_2+h_2,n_3+h_3)-f(n_1,n_2,n_3)+\frac t{2\pi}\log\left(\frac{(n_1+h_1)(n_2+h_2)(n_3+h_3)}{n_1n_2n_3}\right)\right)\right| \\
&\ll x^{125/189}(ABC)x^{-8/9}\cdot A_kA_\ell\left(A_j\sqrt{\frac{x^{5/9}|h_j|}{A_j^3}}+\sqrt{\frac{A_j^3}{x^{5/9}|h_j|}}\right) \\
&\ll x^{125/189+1-8/9}\left(A_jA_kA_\ell\sqrt{\frac{x^{5/9-8/27}}{A_j^2}}+A_jA_kA_\ell\sqrt{\frac{A_j}{x^{5/9}}}\right) \\
&\ll x^{719/378}A_j^{-1}+x^{565/378}\sqrt{A_j}.
\end{align*} 
This is $\ll x^{5/3-1/600}$ as $x^{98/300}\ll A_j\ll x^{101/300}$. Here we have used the bounds $1\leq|h_j|\ll A_jx^{-8/27}$ (as $R\ll x^{1/27}$) and the fact that the second derivative of the phase is $\gg x^{5/9}|h_j|/A_j^3$ for $n_j\not\in\mathcal E$. This gives an admissible bound for the contribution of the small shifts. 

\subsection{Large shifts}\label{high_range}
In this section we show that 
\begin{align}\label{goal_2}
&x^{125/189}\sum_{\substack{h_1,h_2,h_3\in\Z \nonumber\\
|h_j|<H_j\\
x^{1/27}\ll R\ll x^{69/350}}}\bigg|\sum_{n_1,n_2,n_3}v_1\left(\frac{n_1}A\right)v_2\left(\frac{n_2}B\right)v_3\left(\frac{n_3}C\right)v_1\left(\frac{n_1+h_1}A\right)v_2\left(\frac{n_2+h_2}B\right)v_3\left(\frac{n_3+h_3}C\right) \nonumber\\
&\times e\left(f(n_1+h_1,n_2+h_2,n_3+h_3)-f(n_1,n_2,n_3)+\frac t{2\pi}\log\left(\frac{(n_1+h_1)(n_2+h_2)(n_3+h_3)}{n_1n_2n_3}\right)\right)\bigg|\ll x^{314/189}.
\end{align}
Let us first analyse some properties of the function $(y_1,y_2)\mapsto G_{(r_1,r_2,r_3)}(y_1,y_2,1)$. An explicit computation shows that its Hessian at $(u,v)$ is given by
\begin{align*}
H_{G_{(r_1,r_2,r_3)}}(u,v)=\frac{2(uv)^{2/3}}9\begin{pmatrix}
(2r_1/u-r_2/v-r_3)/u^2 & (2r_3-r_1/u-r_2/v)/uv \\
(2r_3-r_1/u-r_2/v)/uv & (2r_2/v-r_1/u-r_3)/v^2
\end{pmatrix}
\end{align*}
and so
\[
\det H_{G_{(r_1,r_2,r_3)}}(u,v)=-\frac{2(uv)^{-2/3}}{27}\left(\left(\frac{r_1}u-\frac{r_2}v\right)^2+\left(\frac{r_1}u-r_3\right)^2+\left(\frac{r_2}v-r_3\right)^2\right).
\]
In our applications $u=C(n_1+h_1/2)/A(n_3+h_3/2)$ and $v=C(n_2+h_2/2)/B(n_3+h_3/2)$. Note that these values belong to the interval $[1/4,4]$. As $|r_3|\ll x^{1/27}$, it follows that either $|r_1|$ or $|r_2|$ equals $R$. From this it clearly follows that this particular point $(u,v)$ the determinant is $\gg R^2$. Moreover, both singular values of the Hessian are $\gg R$ as the entries of the Hessian are $\ll R$. 

Let $w,w'\in[1/4,4]^2$ be arbitrary. Then the fundamental theorem of calculus gives
\[
\nabla G_{(r_1,r_2,r_3)}(w,1)-\nabla G_{(r_1,r_2,r_3)}(w',1)=\int\limits_0^1 H_{G_{(r_1,r_2,r_3)}}(w'+s(w-w'))(w-w')\,\mathrm d s
\]
and from this it is easy to deduce (possibly by covering $[1/4,4]^2$ with finitely many sufficiently small balls) that $\nabla G_{(r_1,r_2,r_3)}(w,1)-\nabla G_{(r_1,r_2,r_3)}(w',1)|\gg R|w-w'|$ and in particular the gradient of $G_{(r_1,r_2,r_3)}$ is locally injective in $\{(w,1)\in\R^3:\,w\in[1/4,4]^2|\}$. This allows us to apply Proposition \ref{Sargos_B} below.   

Let us now return to the main proof. Again using partial summation it suffices to bound the sum 
\begin{align*}
&\sum_{n_1,n_2,n_3}W_{(A,B,C)}(n_1,n_2,n_3,h_1,h_2,h_3) \\
&\qquad\times e\left(G_{(h_1,h_2,h_3)}\left(n_1+\frac{h_1}2,n_2+\frac{h_2}2,n_3+\frac{h_3}2\right)+Q_{(h_1,h_2,h_3)}\left(n_1+\frac{h_1}2,n_2+\frac{h_2}2,n_3+\frac{h_3}2\right)\right).
\end{align*}
We will use Proposition \ref{Sargos_B} to the double $(n_1,n_2)$-sum for fixed $n_3,h_1,h_2,h_3$. We first make the sum amenable for this tool. It is easy to see that the identity
\[
G_{(h_1,h_2,h_3)}(y_1,y_2,y_3)=(M_1M_2)^{2/3}\gamma^{-1}y_3^{-1/3}G_{\left(\frac{\gamma y_3h_1}{M_1},\frac{\gamma y_3h_2}{M_2},\gamma h_3\right)}\left(\frac{y_1}{M_1},\frac{y_2}{M_2},1\right)
\]
holds for any positive $M_1, M_2, \gamma$. To separate the dependence on $y_3$ we wish to choose $M_1,M_2$ so that the function
\[
(y_1,y_2)\mapsto G_{\left(\frac{\gamma y_3h_1}{M_1},\frac{\gamma y_3h_2}{M_2},\gamma h_3\right)}\left(\frac{y_1}{M_1},\frac{y_2}{M_2},1\right)
\]
is independent of $y_3$. For further applications it is also convenient to have $y_1/M_1,y_2/M_2\asymp 1$. As $y_1\asymp A$, $y_2\asymp B$, and $y_3\asymp C$, this naturally leads us to choose 
\[
M_1=\frac{Ay_3}C \quad \text{and} \quad M_2=\frac{By_3}C 
\]
with $\gamma$ being independent of $y_3$. Motivated by the scaling relation 
\[
f(y_1,y_2,y_3)=f\left(\frac{(ABC)^{1/3}y_1}{A},\frac{(ABC)^{1/3}y_2}{B},\frac{(ABC)^{1/3}y_3}{C}\right)
\]
and the desire to have the coefficients of $h_j$'s to be of the form $Y/A,Y/B,Y/C$ for some $Y$, respectively, we will choose $\gamma=(ABC)^{1/3}/C$. 

To simplify the notation we also put $s_{y}:=y/C$. Using the above it follows that
\[
G_{(h_1,h_2,h_3)}(y_1,y_2,y_3)=Xs_{y_3}\cdot G_{(r_1,r_2,r_3)}\left(\frac{y_1}{M_1},\frac{y_2}{M_2},1\right).
\]
A similar computation shows that 
\[
Q_{(h_1,h_2,h_3)}(y_1,y_2,y_3)=\frac1{Xs_{y_3}}Q_{(r_1,r_2,r_3)}\left(\frac{y_1}{M_1},\frac{y_2}{M_2},1\right).
\]
Thus
\begin{align*}
&G_{(h_1,h_2,h_3)}\left(n_1+\frac{h_1}2,n_2+\frac{h_2}2,n_3+\frac{h_3}2\right)+Q_{(h_1,h_2,h_3)}\left(n_1+\frac{h_1}2,n_2+\frac{h_2}2,n_3+\frac{h_3}2\right) \\
&=XRs_{n_3+h_3/2}\cdot\frac1R\left(G_{(r_1,r_2,r_3)}\left(\frac{n_1}{M_1}+\frac{h_1}{2M_1},\frac{n_2}{M_2}+\frac{h_2}{2M_2},1\right)+\frac1{X^2s_{n_3+h_3/2}^2}Q_{(r_1,r_2,r_3)}\left(\frac{n_1}{M_1}+\frac{h_1}{2M_1},\frac{n_2}{M_2}+\frac{h_2}{2M_2},1\right)\right),
\end{align*}
where from now on $M_1=A(n_3+h_3/2)/C$ and $M_2=B(n_3+h_3/2)/C$.

We shall now apply Proposition \ref{Sargos_B} with the above choices of $M_1,M_2,T=XRs_{n_3+h_3/2},p=2,k=7$, and the functions
\[
f_{n_3}(u,v)=\frac1R\left(G_{(r_1,r_2,r_3)}\left(u+\frac{h_1}{2M_1},v+\frac{h_2}{2M_2},1\right)+\frac1{X^2s_{n_3+h_3/2}^2}Q_{(r_1,r_2,r_3)}\left(u+\frac{h_1}{2M_1},v+\frac{h_2}{2M_2},1\right)\right)
\] 
and 
\[
\chi(u,v)=W_{(A,B,C)}(uM_1,vM_2,n_3;h_1,h_2,h_3).
\]
Define the function $p_{y_3}:\R_+^2\longrightarrow\R$ by
\[
p_{y_3}(y_1,y_2):=G_{(r_1,r_2,r_3)}(y_1,y_2,1)-\frac{(A\ell_1,B\ell_2)}X\cdot (y_1,y_2)+\frac1{X^2s_{y_3}^2}Q_{(r_1,r_2,r_3)}(y_1,y_2,1),
\]
where the dependency on $y_3$ enters through $s_{y_3}$. The analysis above shows that the gradient of $p_{y_3}$ is locally injective in $\{(w,1)\in\R^3:\,w\in[1/4,4]^2|\}$ as $|Q_{(r_1,r_2,r_3)}(y_1,y_2,1)/X^2s^2|\ll (R^3+|t|R)/RX^2=o(1)$. For given $(u,v)\in\R^2$, let $w(u,v)\in\R^2$ be the unique point satisfying $\nabla f_{n_3}(w(u,v))=(u,v)$. We also set $N_1:=XR/A$ and $N_2:=XR/B$. 

Then we observe that 
\begin{align*}
f_{n_3}(u,v)=\frac1R\left(p_{y_3}\left((u,v)+\left(\frac{h_1}{2M_1},\frac{h_2}{2M_2}\right)\right)+\frac{(A\ell_1,B\ell_2)}X\cdot\left((u,v)+\left(\frac{h_1}{2M_1}+\frac{h_2}{2M_2}\right)\right)\right)
\end{align*}
and thus
\begin{align*}
f_{n_3}^*\left(\frac{\ell_1}{N_1},\frac{\ell_2}{N_2}\right)=\frac1R\left(p_{y_3}\left(w\left(\frac{\ell_1}{N_1},\frac{\ell_2}{N_2}\right)+\left(\frac{h_1}{2M_1},\frac{h_2}{2M_2}\right)\right)\right)+\frac{h_1\ell_1}{2M_1N_1}+\frac{h_2\ell_2}{2M_2N_2}.
\end{align*}
Noting that 
\begin{align*}
(u,v)=\nabla f_{n_3}(w(u,v))=\frac1R\nabla p_{n_3}\left((u,v)+\left(\frac{h_1}{2M_1},\frac{h_2}{2M_2}\right)\right)+\left(\frac{\ell_1}{N_1},\frac{\ell_2}{N_2}\right)
\end{align*}
it follows that 
\[
w_{n_3+h_3/2}:=w\left(\frac{\ell_1}{N_1},\frac{\ell_2}{N_2}\right)+\left(\frac{h_1}{2M_1},\frac{h_2}{2M_2}\right)
\]
is a stationary point of $p_{n_3+h_3/2}$, i.e., it satisfies $\nabla p_{n_3+h_3/2}(w_{n_3+h_3/2})=(0,0).$

Now Proposition \ref{Sargos_B} gives
\begin{align*}
&\sum_{n_1,n_2}W_{(A,B,C)}(n_1,n_2,n_3;h_1,h_2,h_3) \\
&\qquad\qquad\times e\left(G_{(h_1,h_2,h_3)}\left(n_1+\frac{h_1}2,n_2+\frac{h_2}2,n_3+\frac{h_3}2\right)+Q_{(h_1,h_2,h_3)}\left(n_1+\frac{h_1}2,n_2+\frac{h_2}2,n_3+\frac{h_3}2\right) \right) \\
&=\frac{AB\left(n_3+\frac{h_3}2\right)}{CXR}\sum_{\ell_1,\ell_2}\frac{\chi\left(w\left(\frac{A\ell_1}{XR},\frac{B\ell_2}{XR}\right)\right)}{|\det(H_{p_{n_3+h_3/2}}(w_{n_3+h_3/2})/R)|^{1/2}} \\
&\qquad\qquad\qquad\qquad\times e\left(\frac{X\left(n_3+\frac{h_3}2\right)}Cp_{n_3+h_3/2}(w_{n_3+h_3/2})+\frac{\ell_1h_1+\ell_2h_2}2\right)+O\left((XR)^{1/2}\right).
\end{align*}
Indeed, the error term arises from noting that $R_0T^{1/2}\delta^{-2}\ll (XR)^{1/2}$, $R_0T^2(T\delta^6)^{-6},\,(T+M_1)(T+M_2)(T\delta^2)^{-6}\ll (XR)^{-4}$, which in turn hold as $R_0\ll M_1M_2N_1N_2T^{-2}\ll 1$. Hence, the error terms contribute 
\begin{align}\label{error}
\ll x^{125/189}H_1H_2H_3 C(XR)^{1/2}\ll x^{841/525}
\end{align}
to the upper bound for (\ref{prel_est}) as $R\ll x^{69/350}$. 

We are led to analyse the expression
\begin{align*}
\frac{AB}{XRC}\sum_{\ell_1,\ell_2\in\Z}e\left(\frac{\ell_1h_1+\ell_2h_2}2\right)\sum_{n_3\in\Z}\frac{\left(n_3+\frac{h_3}2\right)\chi\left(w\left(\frac{A\ell_1}{XR},\frac{B\ell_2}{XR}\right)\right)}{|\det( H_{p_{n_3+h_3/2}}(w_{n_3+h_3/2})/R)|^{1/2}}e\left(\frac{X\left(n_3+\frac{h_3}2\right)}Cp_{n_3+h_3/2}(w_{n_3+h_3/2})\right).
\end{align*}
Let $\Omega$ be a compact open subset of $(0,\infty)^2$ for which the gradient of $G_{(r_1,r_2,r_3)}$ is injective and both the singular values of $H_{G_{(r_1,r_2,r_3)}}$ are $\asymp R$. Put $U=\nabla(G_{(r_1,r_2,r_3)}/R)(\Omega)$. We split the double $(\ell_1,\ell_2)$-sum into two parts, one corresponding to those pairs $(\ell_1,\ell_2)\in\Z^2$ with $(A\ell_1/XR,B\ell_2/XR)\in U$ and $\text{dist}((A\ell_1/XR,B\ell_2/XR),U^c)\geq c_1$, and the other corresponding to the complement in $\Z^2$. It is not hard to see that by choosing $c_1>0$ to be sufficiently small, the contribution corresponding to the latter pairs $(\ell_1,\ell_2)\in\Z^2$ vanishes due to support of the function $\chi$. 

Thus, let us then focus on the contribution from the former terms, which is given by
\begin{align}\label{U-sum}
&\frac{AB}{XRC}\sum_{\substack{\ell_1,\ell_2\in\Z \\
\left(\frac{A\ell_1}{XR},\frac{B\ell_2}{XR}\right)\in U\\
\text{dist}\left(\left(\frac{A\ell_1}{XR},\frac{B\ell_2}{XR}\right),U^c\right)\geq c_1}}e\left(\frac{\ell_1h_1+\ell_2h_2}2\right)\sum_{n_3\in\Z}\frac{\left(n_3+\frac{h_3}2\right)\chi\left(w\left(\frac{\ell_1}{N_1},\frac{\ell_2}{N_2}\right)\right)}{|\det(H_{p_{n_3+h_3/2}}(w_{n_3+h_3/2})/R)|^{1/2}}e\left(\frac{X\left(n_3+\frac{h_3}2\right)}Cp_{n_3+h_3/2}(w_{n_3+h_3/2})\right).
\end{align}
For each retained pair $(\ell_1,\ell_2)$, let $w_0=w_0(\ell_1,\ell_2)\in\Omega$ be such that $\nabla G_{(r_1,r_2,r_3)}(w_0,1)=(A\ell_1,B\ell_2)/X$. Let us first estimate the difference $w_{y_3}-w_0$. By definition, the critical point $w_{y_3}\in\R^2$ of $p_{y_3}$ satisfies
\[
\nabla G_{(r_1,r_2,r_3)}(w_{y_3},1)-\frac{(A\ell_1,B\ell_2)}X+\frac{\nabla Q_{(r_1,r_2,r_3)}(w_{y_3},1)}{X^2s^2}=(0,0),
\]
and therefore 
\[
\nabla G_{(r_1,r_2,r_3)}(w_{y_3},1)-\nabla G_{(r_1,r_2,r_3)}(w_{0},1)=-\frac{C^2\nabla Q_{(r_1,r_2,r_3)}(w_{y_3},1)}{X^2y_3^2}.
\]
On the other hand, recall that $|\nabla G_{(r_1,r_2,r_3)}(w_{y_3},1)-\nabla G_{(r_1,r_2,r_3)}(w_{y_0},1)|\gg R|w_{y_3}-w_0|$ and so
\begin{align*}
|w_{y_3}-w_0|&\ll\frac1R|\nabla G_{(r_1,r_2,r_3)}(w_{y_3},1)-\nabla G_{(r_1,r_2,r_3)}(w_{0})| \\
&\ll\frac 1R\left|\frac{C^2\nabla Q_{(r_1,r_2,r_3)}(w_{y_3},1)}{X^2y_3^2}\right| \\
&\ll \frac{R^2+|t|}{X^2}
\end{align*}
for $y_3\asymp C$. Hence,
\begin{align}\label{dist-est}
w_{y_3}-w_0=O\left(\frac{R^2+|t|}{X^2}\right).
\end{align}

Let us now write
\[
p_{n_3+h_3/2}(w_{n_3+h_3/2})=p_{n_3+h_3/2}(w_0)+(p_{n_3+h_3/2}(w_{n_3+h_3/2})-p_{n_3+h_3/2}(w_0))
\]
inside the exponential and set 
\[
V(y):=\frac{y\times\chi\left(w\left(\frac{A\ell_1}{XR},\frac{B\ell_2}{XR}\right)\right)}{|\det( H_{p_{Cy}}(w_{Cy})/R)|^{1/2}}e\left(\frac{Xy}C\left(p_{Cy}(w_{Cy})-p_{y}(w_0)\right)\right).
\]
The function $V$ has bounded derivatives with respect to $y$ and its support is contained in a fixed subinterval of $(0,\infty)$. Indeed, this can be checked using (\ref{dist-est}) and the identity
\begin{align*}
\frac{\mathrm d w_{y}}{\mathrm d y}=-(H_{p_{y}}(w_{y}))^{-1}(\partial_{y}\nabla p_{y})(w_{y})=2C^2 H_{p_{y}}(w_{y})^{-1}\nabla Q_{(r_1,r_2,r_3)}(w_{y})/X^2y^2,
\end{align*}
which follows by differentiating the equation $\nabla p_{y_3}(w_{y_3})=(0,0)$.

Applying the Poisson summation formula to the $n_3$-sum we see that (\ref{U-sum}) is given by
\begin{align}\label{MT-prelim}
\sum_{\substack{\ell_1,\ell_2\in\Z \\
\left(\frac{A\ell_1}{XR},\frac{B\ell_2}{XR}\right)\in U\\
\text{dist}\left(\left(\frac{A\ell_1}{XR},\frac{B\ell_2}{XR}\right),U^c\right)\geq c_2}}\sum_{\ell_3\in\Z}e\left(\frac{\ell_1h_1+\ell_2h_2+\ell_3h_3}2\right)I_{(h_1,h_2,h_3)}(\ell_1,\ell_2,\ell_3),
\end{align}
where 
\[
I_{(h_1,h_2,h_3)}(\ell_1,\ell_2,\ell_3):=\frac{X^2}R\int\limits_0^\infty V(y)e\left(Xy\left(G_{(r_1,r_2,r_3)}(w_0,1)-\frac{(A\ell_1,B\ell_2)\cdot w_0+C\ell_3}X\right)+\frac{Q_{(r_1,r_2,r_3)}(w_0,1)}{Xy}\right)\,\mathrm d y.
\]
The first derivative of the phase equals
\[
X\left(G_{(r_1,r_2,r_3)}(w_0,1)-\frac{(A\ell_1,B\ell_2)\cdot w_0+C\ell_3}X\right)-\frac{Q_{(r_1,r_2,r_3)}(w_0,1)}{Xy^2}.
\]
We have $A|\ell_1|,B|\ell_2|\ll XR$ and $Q_r(w_0,1)\ll R^3+|t|R$. For $C|\ell_3|\gg XR$ repeated integration by parts shows that these terms contribute negligibly to the triple sum. 

Fix a sufficiently large positive absolute constant $c_2$, put
\[
\Delta:=R^{-1/2}+\frac{R^3}{X^2},
\]
and define the set\footnote{Note that the conditions in the definition of $\mathcal B$ automatically guarantee that the restriction $C|\ell_3|\ll XR$ holds as $|G_{(r_1,r_2,r_3)}(w_0,1)|\ll R$, $A|\ell_1|,B|\ell_2|\ll XR$ and $\Delta\ll R$.} 
\begin{align*}
&\mathcal B:=\bigg\{(\ell_1,\ell_2,\ell_3)\in\Z^3:\,\left(\frac{A\ell_1}{XR},\frac{B\ell_2}{XR}\right)\in U,\,\text{dist}\left(\left(\frac{A\ell_1}{XR},\frac{B\ell_2}{XR}\right),U^c\right)\geq c_1, \\
&\qquad\qquad\qquad\left|G_{(r_1,r_2,r_3)}(w_0,1)-\frac{(A\ell_1,B\ell_2)\cdot w_0+C\ell_3}X\right|\leq c_2\Delta\bigg\}.
\end{align*}
Using repeated integration by parts we see that the terms with $(\ell_1,\ell_2,\ell_3)\not\in\mathcal B$ contribute a negligible amount to (\ref{MT-prelim}) as $X\Delta\geq XR^{-1/2}\gg x^{493/2100}$. By Lemma \ref{Lattice_point_count} we know that 
\[
|\mathcal B|\ll R^2\Delta+\frac R\Delta. 
\]
To estimate the quantity 
\[
\sum_{(\ell_1,\ell_2,\ell_3)\in\mathcal B}|I_{(h_1,h_2,h_3)}(\ell_1,\ell_2,\ell_3)|
\]
we distinguish two cases.

Suppose first that $x^{1/27}\ll R\ll x^{1/9+1/600}$. Then $R^{7/2}\ll X^2$ and so $|\mathcal B|\ll R^{3/2}$. Now estimating trivially we have
\[
\sum_{(\ell_1,\ell_2,\ell_3)\in\mathcal B}|I_{(h_1,h_2,h_3)}(\ell_1,\ell_2,\ell_3)|\ll X^2R^{1/2}\ll x^{1/400}\frac{X^{5/2}}R.
\]
On the other hand, if $x^{1/9+1/600}\ll R\ll x^{69/350}$, then $|r_1|=R$ (as $|r_2|\ll x^{1/9+1/600},\,|r_3|\ll x^{1/27}$ and $C\gg x^{1/3}$) and by a direct computation we have 
\begin{align*}
D_{(r_1,r_2,r_3)}^3f(w_0,1)&=r_1^3\partial_{r_1}^3f(w_0,1)+O\left(R^2x^{1/9+1/600}\right) \\
&=\frac49 r_1^3v_0^{2/3}u_0^{-7/3}+O\left(R^2x^{1/9+1/600}\right) \\
&\asymp R^3,
\end{align*}
where we have written $w_0=(u_0,v_0)\in\R^2$.

It follows that $|Q_{(r_1,r_2,r_3)}(w_0,1)|\asymp R^3$ as the summand involving $t$ is $\ll |t|R=o(R^3)$. The second derivative of the phase in $I_{(h_1,h_2,h_3)}(\ell_1,\ell_2,\ell_3)$ equals $2Q_{(r_1,r_2,r_3)}(w_0,1)/Xy^3$, which is of size $\asymp R^3/X$. Thus the second derivative test gives the bound
\[
I_{(h_1,h_2,h_3)}(\ell_1,\ell_2,\ell_3)\ll\frac{X^2}R\sqrt{\frac X{R^3}}.
\]
In this case we therefore have
\begin{align*}
\sum_{(\ell_1,\ell_2,\ell_3)\in\mathcal B}|I_{(h_1,h_2,h_3)}(\ell_1,\ell_2,\ell_3)|&\ll|\mathcal B|\cdot\frac{X^2}R\sqrt{\frac X{R^3}} \\
&\ll\left(R^2\Delta+\frac R\Delta\right)\cdot\frac{X^2}R\sqrt{\frac X{R^3}} \\
&\ll\frac{X^{5/2}}R+X^{1/2}R^{5/2}.
\end{align*}

Combining the two cases, we have
\[
\sum_{(\ell_1,\ell_2,\ell_3)\in\mathcal B}|I_{(h_1,h_2,h_3)}(\ell_1,\ell_2,\ell_3)|\ll x^{1/400}\frac{X^{5/2}}R+X^{1/2}R^{5/2}. 
\]

Now, from (\ref{prel_est}) and (\ref{error}) we have
\begin{align*}
&\left|\sum_{a,b,c}v_1\left(\frac aA\right)v_2\left(\frac bB\right)v_3\left(\frac cC\right)e\left(\frac32(abc)^{2/3}+\frac t{2\pi}\log\left(\frac{abc}{ABC}\right)\right)\right|^2 \\
&\ll x^{125/189}\sum_{\substack{h_1,h_2,h_3\\
|h_j|<H_j\\
R\gg x^{1/27}}}\left|\sum_{(\ell_1,\ell_2,\ell_3)\in\mathcal B}e\left(\frac{\ell_1h_1+\ell_2h_2+\ell_3h_3}2\right)I_{(h_1,h_2,h_3)}(\ell_1,\ell_2,\ell_3)\right|+x^{841/525}+x^{314/189} \\
&\ll x^{125/189}\sum_{\substack{h_1,h_2,h_3\\
|h_j|<H_j\\
R\gg x^{1/27}}}\sum_{(\ell_1,\ell_2,\ell_3)\in\mathcal B}|I_{(h_1,h_2,h_3)}(\ell_1,\ell_2,\ell_3)|+x^{314/189} \\
&\ll x^{125/189}\sum_{\substack{h_1,h_2,h_3\\
|h_j|<H_j\\
R\gg x^{1/27}}}\left(x^{1/400}\frac{X^{5/2}}R+X^{1/2}R^{5/2}\right)+x^{314/189}.
\end{align*}
As $R\geq X|h_1|/A\geq|h_1|$, the first summand contributes
\begin{align*}
&\ll x^{125/189+1/400}X^{5/2}H_2H_3\sum_{|h_1|<H_1}\frac1{1+|h_1|} \\
&\ll x^{23/14+1/400}\log x.
\end{align*}
For the second summand, note that $R\ll x^{4/21+1/150}=x^{69/350}$ (which follows from the fact that $\max\{|h_1|,|h_2|,|h_3|\}\ll x^{4/21}$ and $A\gg x/C^2\gg x^{98/300}$ when $C\ll x^{101/300}$). Thus 
\begin{align*}
x^{125/189}\sum_{\substack{h_1,h_2,h_3\\
|h_j|<H_j}}X^{1/2}R^{5/2}\ll x^{125/189}H_1H_2H_3X^{1/2}x^{(5/2)\cdot(69/350)}\ll x^{697/420}.
\end{align*}
Hence, we have shown established (\ref{goal_2}). This completes the treatment of the range $x^{1/3}\ll C\ll x^{101/300}$.

\section{Proof of Theorem \ref{exp_sum}}

\noindent Combining all the estimates we have shown that 
\[
\sum_{m\leq x}d_3(m)e\left(\frac32 m^{2/3}\right)\ll_\eps x^{499/600+\eps}+x^{4/5+\eps}+x^{314/189},
\]
which is $\ll x^{5/6-1/1200}$ by taking $\eps>0$ to be sufficiently small. This concludes the proof of Theorem \ref{exp_sum} and hence also the proof of Theorem \ref{Main_theorem}. \qed 

\bibliography{Hardy}
\bibliographystyle{plain}
\end{document}